\documentclass [12pt]{article}
\usepackage{graphicx,amssymb,amsfonts,latexsym,amsmath,amsthm,times}
\usepackage{epsfig}
\usepackage{color}
\usepackage[a4paper]{geometry}
\def\lanbox{\hbox{$\, \vrule height 0.25cm width 0.25cm depth 0.01cm \,$}}

\numberwithin{equation}{section}

\begin{document}

\vspace*{1.4cm}

\normalsize \centerline{\Large \bf SOLVABILITY
OF CERTAIN INTEGRO-}

\medskip

\centerline{\Large\bf DIFFERENTIAL EQUATIONS WITH  LAPLACE}

\medskip

\centerline{\Large\bf  OPERATOR AND SUPERDIFFUSION}

\vspace*{1cm}

\centerline{\bf Vitali Vougalter$^{1*}$, Vitaly Volpert$^{2,3}$    }

\vspace*{0.5cm}

\centerline{$^{1*}$ Department of Mathematics, University
of Toronto}

\centerline{Toronto, Ontario, M5S 2E4, Canada}

\centerline{ e-mail: vitali@math.toronto.edu}

\medskip

\centerline{$^2$ Institute Camille Jordan, UMR 5208 CNRS,
University Lyon 1}

\centerline{ Villeurbanne, 69622, France}

\centerline{$^3$ Peoples’ Friendship University of Russia, 6 Miklukho-Maklaya St.} 

\centerline{
117198 Moscow, Russia}

\centerline{e-mail: volpert@math.univ-lyon1.fr}

\medskip


\vspace*{0.25cm}

\noindent {\bf Abstract:}
The article is devoted to the studies of the existence of solutions of an
integro-differential equation in the case of the difference of the standard Laplacian
and the square root of the negative Laplacian in the diffusion term. The proof
of the existence of solutions is based on a fixed point technique. Solvability
conditions for the non-Fredholm elliptic operators in unbounded domains are being used.

\vspace*{0.25cm}



\vspace*{0.5cm}

\bigskip

\bigskip


\setcounter{equation}{0}

\section{\bf Introduction}

\medskip

The present work deals with the studies of the existence of the stationary
solutions of the following integro-differential problem
\begin{equation}
\label{h}
\frac{\partial u}{\partial t} =
D[-\sqrt{-\Delta}+\Delta]u +
\int_{{\mathbb R}^{3}}K(x-y)g(u(y,t))dy + f(x).
\end{equation}
The equations of this type are important for the cell population dynamics. The results of the article
are derived for this particular value of the dimension
which is based on the solvability of the linear Poisson type problem (\ref{lp}) and the
applicability of the Sobolev embedding (\ref{e}) used later in the fixed point argument. Existence of stationary solutions in
$H^{2}({\mathbb R}^{3})$ for the integro-differential equation analogous to  (\ref{h}) involving only the square root
of the negative Laplacian in the diffusion term was covered in ~\cite{VV17} (see also ~\cite{VV18}).
The situation in $H^{3}({\mathbb R}^{5})$ for our problem containing
a single Laplace operator in the diffusion term was discussed in
~\cite{VV15} (see also ~\cite{VV111}).
The space variable $x$ in this context is
correspondent to the cell genotype,
$u(x,t)$ denotes the cell density as a function of the genotype and time.

The right side of our problem describes the evolution of the cell density by
virtue of the cell proliferation, mutations and cell influx/efflux.
The Laplace operator in the diffusion term in (\ref{h}) corresponds to
the change of the genotype via the small random mutations.
The square root of the negative Laplacian there represents a particular case of the
superdiffusion actively studied in relation with the numerous applications in plasma physics 
and turbulence (see ~\cite{CLZ01}, ~\cite{SWS93}), surface diffusion (see ~\cite{MJSRH03}, ~\cite{SLLSR04}),
semiconductors (see ~\cite{SM75}) and so on. The physical meaning  of the superdiffusion is that the random
process occurs with longer jumps compared to the normal diffusion. The moments of the jump length
distribution are finite in the situation of the normal diffusion, but this is not the case for the superdiffusion.

The integral production term in (\ref{h}) describes the large
mutations. The function $g(u)$ stands for the rate of the cell birth depending
on $u$
(density dependent proliferation), and the kernel $K(x-y)$ denotes
the proportion of the newly born cells changing their genotype from
$y$ to $x$.
We assume here that it depends on the distance between the genotypes.
The last term in the right side of (\ref{h}) has the meaning of
the influx or efflux of cells for different genotypes.

We set here $D=1$ and establish the existence of solutions of the problem
\begin{equation}
\label{p}
[-\sqrt{-\Delta}+\Delta]u +\int_{{\mathbb R}^{3}} K(x-y)g(u(y))dy +
f(x) = 0.
\end{equation}
Here and further down we consider the stationary solutions. Thus, we omit the
time variable $t$ and write $u(x)$ instead of $u(x,t)$.
Let us deal with the situation when the linear part of such operator fails to
satisfy the Fredholm property. As a consequence, the standard techniques of
the nonlinear analysis may not be used. We apply the solvability conditions
for the operators without the Fredholm property along with the method of contraction mappings.
In ~\cite{EV25} the authors establish
the global well-posedness of an integro-differential equation with the fractional Laplacian
and the drift term.

Consider the equation
\begin{equation}
\label{eq1}
 -\Delta u + V(x) u - a u=f,
\end{equation}
where $u \in E= H^{2}({\mathbb R}^{d})$ and  $f \in F=
L^{2}({\mathbb R}^{d}), \ d\in {\mathbb N}$, $a$ is a constant and
the scalar potential function $V(x)$ either vanishes identically in the whole space
or tends to $0$ at infinity. When $a \geq 0$, the origin belongs to the essential spectrum of the
operator $A : E \to F$ corresponding to the left  side of problem
(\ref{eq1}) . Consequently, this operator does not
satisfy the Fredholm property. Particularly, its range is not closed, for $d>1$
the kernel and the cokernel are not finite-dimensional 
(see e.g. ~\cite{RS78} or standard results on Fredholm operators and the essential spectrum).
The present work is devoted to the studies of certain properties
of the operators of this kind. Note that the elliptic problems involving
non-Fredholm operators were treated extensively in recent years.
Methods in weighted Sobolev and H\"older spaces were developed in
~\cite{Amrouche1997}, ~\cite{Amrouche2008}, ~\cite{Bolley1993},
~\cite{Bolley2001}, ~\cite{B88}. The non-Fredholm Schr\"odinger type operators
were studied using the methods of the spectral and the
scattering theory in ~\cite{EV22}, ~\cite{V2011}, ~\cite{VV08}, ~\cite{VV14}, ~\cite{VV17}, ~\cite{VV181}.
The nonlinear equations containing non-Fredholm elliptic operators were covered in ~\cite{EV22}, ~\cite{EV24}, ~\cite{VV111},
~\cite{VV14}, ~\cite{VV15}, ~\cite{VV17}, ~\cite{VV18}.
The important applications to the theory of the reaction-diffusion
equations were developed in ~\cite{DMV05}, ~\cite{DMV08}. Fredholm structures,
topological invariants and applications were discussed in ~\cite{E09}.
The articles ~\cite{GS05} and ~\cite{RS01} are significant for the understanding
of the Fredholm and properness properties of the quasilinear elliptic systems
of the second order and of the operators of this kind on ${\mathbb R}^{N}$.
The operators without
the Fredholm property appear also when studying the wave systems with an infinite
number of localized traveling waves (see ~\cite{AMP14}). The standing lattice
solitons in the discrete NLS equation with saturation were studied in
~\cite{AKLP19}. Existence of solutions for nonlinear equations with mixed local and nonlocal operators
was established in ~\cite{I26}. Stability results for evolution equations involving superposition operators of mixed fractional
orders were derived in ~\cite{KK25}. Mixed local and nonlocal elliptic operators in the context of the regularity and maximum principles
were covered in ~\cite{BDVV22}. Front propagation problems with superdiffusion were treated actively in recent years
(see e.g. ~\cite{VNN10}, ~\cite{VNN13}).
Note that for $a=0$ the operator $A$ introduced above is Fredholm in certain properly chosen weighted
spaces (see \cite{Amrouche1997}, \cite{Amrouche2008}, \cite{Bolley1993},
\cite{Bolley2001}, \cite{B88}). However, the case when $a \neq 0$ is significantly
different and the method developed in these papers  cannot be used. 

\medskip

We set $K(x) = \varepsilon {\cal K}(x)$, where $\varepsilon \geq 0$. This means that 
the reproduction rate is much less than that of the diffusion and the cell influx or efflux.
Let us keep for simplicity the notation  ${\cal K}(x)$ for our rescaled kernel.
Suppose that the conditions below are fulfilled.

\medskip

\noindent
{\bf Assumption 1.1.}  {\it Suppose that $f(x): {\mathbb R}^{3}\to {\mathbb R}$ does not vanish identically in the whole space, so that
$f(x)\in L^{1}({\mathbb R}^{3})\cap L^{2}({\mathbb R}^{3})$. Assume also that
${\cal K}(x): {\mathbb R}^{3}\to {\mathbb R}$ is nontrivial and
${\cal K}(x)\in L^{1}({\mathbb R}^{3})\cap L^{2}({\mathbb R}^{3})$.}

\bigskip

Let us choose the space dimension $d=3$ in our article, which is relevant to the solvability
conditions for the linear Poisson type problem (\ref{lp}) formulated in
Lemma 4.1 below and to the applicability of the Sobolev embedding (\ref{e}). From the perspective of the applications, the space
dimension is not restricted to $d=3$ since our space variable is correspondent to
the cell genotype but not to the usual physical space. 

Throughout the article we use the Sobolev space
$$
H^{2}({\mathbb R}^{d}):=\big\{u(x):{\mathbb R}^{d}\to {\mathbb R} \ | \
u(x)\in L^{2}({\mathbb R}^{d}), \ \Delta u(x) \in L^{2}
({\mathbb R}^{d}) \big\},
$$
which is equipped with the norm
\begin{equation}
\label{n}
\|u\|_{H^{2}({\mathbb R}^{d})}^{2}:=\|u\|_{L^{2}({\mathbb R}^{d})}^{2}+
\big\|\Delta u\big\|_{L^{2}({\mathbb R}^{d})}^{2}.
\end{equation}
Such norm is equivalent to the standard $H^{2}({\mathbb R}^{d})$  norm because
the $L^2({\mathbb R}^{d})$ norms of all the partial derivatives of $u$ of the orders
from the first to the second one can be controlled by the $L^2({\mathbb R}^{d})$ norms
of $u$ and $\Delta  u$.
According to the standard Sobolev embedding in dimensions $d\leq 3$, we have
\begin{equation}
\label{e}
\|u\|_{L^{\infty}({\mathbb R}^{d})}\leq c_{e}\|u\|_{H^{2}({\mathbb R}^{d})},
\end{equation}
where $c_{e}>0$ is the constant of the embedding. 
When the nonnegative parameter $\varepsilon$ is trivial, we obtain the
linear Poisson type problem (\ref{lp}) for $x\in {\mathbb R}^{3}$.
By virtue of the result of Lemma 4.1 further down along with Assumption 1.1, equation (\ref{lp})
has a unique solution
\begin{equation}
\label{u0}
u_{0}(x)\in H^{2}({\mathbb R}^{3}).
\end{equation}
Evidently, (\ref{u0}) is nontrivial because the function $f(x)$ does not vanish identically in the whole space
as we assume.

We look for the resulting solution of nonlinear equation (\ref{p}) as
\begin{equation}
\label{r}
u(x)=u_{0}(x)+u_{p}(x).
\end{equation}
Clearly, we arrive at the perturbative problem
\begin{equation}
\label{pert}
[\sqrt{-\Delta}-\Delta]u_{p}(x)=\varepsilon \int_{{\mathbb R}^{3}}
{\cal K}(x-y)g(u_{0}(y)+u_{p}(y))dy.
\end{equation}
For the technical purposes we use a closed ball in the Sobolev space, namely
\begin{equation}
\label{b}
B_{\rho}:=\{u(x)\in H^{2}({\mathbb R}^{3}) \ | \ \|u\|_{H^{2}({\mathbb R}^{3})}\leq
\rho \}, \quad 0<\rho\leq 1.
\end{equation}
Let us seek the solution of equation (\ref{pert}) as the fixed point of the
auxiliary nonlinear problem
\begin{equation}
\label{aux}
[\sqrt{-\Delta}-\Delta]u(x)=\varepsilon \int_{{\mathbb R}^{3}}
{\cal K}(x-y)g(u_{0}(y)+v(y))dy
\end{equation}
in ball (\ref{b}). For a given function $v(y)$ this is an equation with
respect to $u(x)$.
The left side of (\ref{aux}) contains the linear operator which does not satisfy
the Fredholm property
\begin{equation}
\label{l}  
l:=\sqrt{-\Delta}-\Delta:
H^{2}({\mathbb R}^{3})\to L^{2}({\mathbb R}^{3}).
\end{equation}
It is defined via the spectral calculus. This is the pseudo-differential operator with the symbol $|p|+p^{2}$, so that
$$
lu(x)=\frac{1}{(2\pi)^{\frac{3}{2}}}\int_{{\mathbb R}^{3}}(|p|+p^{2})
\widehat{u}(p)e^{ip.x}dp, \quad u(x)\in H^{2}({\mathbb R}^{3})
$$
with the standard Fourier transform defined in (\ref{f}).
Obviously, the essential spectrum of (\ref{l}) fills the nonnegative semi-axis
$[0, +\infty)$.
Therefore, such operator has no bounded inverse. The similar situations
appeared in previous papers ~\cite{VV111} and ~\cite{VV14}. But as distinct from the
present article, the equations discussed there required the orthogonality relations.
Persistence of pulses for some local reaction-diffusion problems via  the fixed 
point technique was treated in ~\cite{CV21}.
But the Schr\"odinger type operator contained in the nonlinear
equation there possessed the Fredholm property.

We define the interval on the real line
\begin{equation}
\label{i}
I:=\big[-c_{e}\|u_{0}\|_{H^{2}({\mathbb R}^{3})}-c_{e}, \
c_{e}\|u_{0}\|_{H^{2}({\mathbb R}^{3})}+c_{e}\big]
\end{equation}
and the closed ball in the space of $C^{2}(I)$ functions, namely
\begin{equation}
\label{M}
D_{M}:=\{g(z)\in C^{2}(I) \ | \ \|g\|_{C^{2}(I)}\leq M \}, \quad M>0.
\end{equation}
The norm used in (\ref{M})
\begin{equation}
\label{gn}
\|g\|_{C^{2}(I)}:=\|g\|_{C(I)}+\|g'\|_{C(I)}+\|g''\|_{C(I)},
\end{equation}
where $\|g\|_{C(I)}:=\hbox{max}_{z\in I}|g(z)|$.

Let us impose the following technical conditions on the nonlinear part of
problem  (\ref{p}). It will vanish at the origin along with its first
derivative. From the point of view of the biological applications, $g(z)$ can
be, for instance the quadratic function describing the cell-cell interaction.

\bigskip

\noindent
{\bf Assumption 1.2.} {\it Suppose that $g(z): {\mathbb R}\to {\mathbb R}$, so that
$g(0)=0$ and $g'(0)=0$. In addition, we assume that $g(z)\in D_{M}$ and
it does not vanish identically on the interval $I$}.

\bigskip

The conditions that the nonlinear function $g$ is trivial
at the origin along with its first derivative are used to obtain
the corresponding estimates on the norms needed for the contraction argument.
We introduce the operator $\tau_g$, such that $u = \tau_g v$, where $u$ is a
solution of equation (\ref{aux}). Our first main proposition is as follows.

\bigskip

\noindent
{\bf Theorem 1.3.} {\it Suppose that Assumptions 1.1 and 1.2 hold. Then 
for every $\rho\in (0, 1]$ problem (\ref{aux})
defines the map $\tau_{g}: B_{\rho}\to B_{\rho}$, which is a strict contraction
for all
$$
0<\varepsilon\leq
$$
\begin{equation}
\label{eps}  
\frac{\rho}{M(\|u_{0}\|_{H^{2}({\mathbb R}^{3})}+1)^{2}
\Big[\frac{\|{\cal K}\|_{L^{1}({\mathbb R}^{3})}^{2}
(\|u_{0}\|_{H^{2}({\mathbb R}^{3})}+1)^{-\frac{2}{3}}3}{2^{\frac{2}{3}}{\pi}^{\frac{4}{3}}}
+\|{\cal K}\|_{L^{2}({\mathbb R}^{3})}^{2}\Big]^{\frac{1}{2}}}.
\end{equation}
The unique fixed point $u_{p}(x)$ of this map $\tau_{g}$ is the only solution of
equation (\ref{pert}) in $B_{\rho}$.}

\bigskip

Note that the resulting solution of problem (\ref{p}) given by formula (\ref{r})
will not vanish identically in ${\mathbb R}^{3}$ since the source term $f(x)$ is nontrivial and
$g(0)=0$ as assumed.

We have the following elementary statement.

\bigskip

\noindent
{\bf Lemma 1.4.} {\it For $R\in (0, +\infty)$  consider the
function
$$
\varphi(R):=\alpha R+\frac{1}{R^{2}}, \quad \alpha>0.
$$
It achieves the minimal value at \
$\displaystyle{R^{*}:=\Bigg(\frac{2}{\alpha }\Bigg)^{\frac{1}{3}}}$,
which equals to}
$$
\varphi(R^{*})=\frac{3}{2^{\frac{2}{3}}}{\alpha}^{\frac{2}{3}}.
$$

\bigskip

Our second main result is devoted to the continuity of the resulting solution
of problem (\ref{p}) given by (\ref{r}) with respect to
the nonlinear function $g$.

\bigskip

\noindent
{\bf Theorem 1.5.} {\it Let $j=1,2$, the assumptions of Theorem 1.3 are valid,
so that $u_{p,j}(x)$ is the unique fixed point of the map
$\tau_{g_{j}}: B_{\rho}\to B_{\rho}$, which is a strict contraction for all the values
of $\varepsilon$ satisfying inequality (\ref{eps})
and the resulting solution of equation (\ref{p}) with
$g(z)=g_{j}(z)$ is given by
\begin{equation}
\label{ressol}  
u_{j}(x)=u_{0}(x)+u_{p,j}(x).
\end{equation}
Then for all the values of the parameter $\varepsilon$, which satisfy bound (\ref{eps}),
the estimate
$$
\|u_{1}-u_{2}\|_{H^{2}({\mathbb R}^{3})}\leq \frac{\varepsilon}{1-\varepsilon \sigma}
(\|u_{0}\|_{H^{2}({\mathbb R}^{3})}+1)^{2}\times
$$
\begin{equation}
\label{cont}
\Bigg[\frac{\|{\cal K}\|_{L^{1}({\mathbb R}^{3})}^{2}
(\|u_{0}\|_{H^{2}({\mathbb R}^{3})}+1)^{-\frac{2}{3}}3}
{{2}^{\frac{2}{3}}4{\pi}^{\frac{4}{3}}}+
\frac{\|{\cal K}\|_{L^{2}({\mathbb R}^{3})}^{2}}{4}\Bigg]^{\frac{1}{2}}\|g_{1}-g_{2}\|_{C^{2}(I)}
\end{equation}
holds.}

\bigskip

Note that $\sigma$ was defined in formula (\ref{sig}) below.
We proceed to the proof of our first main statement.

\bigskip


\setcounter{equation}{0}

\section{\bf The existence of the perturbed solution}

\bigskip

\noindent
{\it Proof of Theorem 1.3.} We choose an arbitrary $v(x)\in B_{\rho}$ and
denote the term contained in the integral expression in the right side of
(\ref{aux}) as
$$
G(x):=g(u_{0}(x)+v(x)).
$$
Let us use the standard Fourier transform
\begin{equation}
\label{f}
\widehat{\phi}(p):=\frac{1}{(2\pi)^{\frac{d}{2}}}\int_{{\mathbb R}^{d}}\phi(x)
e^{-ip.x}dx, \quad p\in {\mathbb R}^{d}
\end{equation}
with $d=3$ in the main part of the work. Clearly, the upper bound
\begin{equation}
\label{fub}
\|\widehat{\phi}(p)\|_{L^{\infty}({\mathbb R}^{d})}\leq \frac{1}{(2\pi)^{\frac{d}{2}}}
\|\phi(x)\|_{L^{1}({\mathbb R}^{d})}
\end{equation}
holds (see e.g. ~\cite{LL97}). We apply (\ref{f}) to both sides of problem (\ref{aux}) and arrive at
$$
\widehat{u}(p)=\varepsilon (2\pi)^{\frac{3}{2}}
\frac{\widehat{\cal K}(p)\widehat{G}(p)}{|p|+p^{2}}.
$$
Thus, for the norm we obtain
\begin{equation}
\label{un}
\|u\|_{L^{2}({\mathbb R}^{3})}^{2}={(2\pi)}^{3} \varepsilon^{2}\int_{{\mathbb R}^{3}}
\frac{|\widehat{\cal K}(p)|^{2}|\widehat{G}(p)|^{2}}
{[|p|+p^{2}]^{2}}dp.
\end{equation}
We use the analog of inequality (\ref{fub}) applied to functions ${\cal K}$ and $G$ with
$R>0$, so that
$$
{(2\pi)}^{3} \varepsilon^{2}\int_{{\mathbb R}^{3}}
\frac{|\widehat{\cal K}(p)|^{2}|\widehat{G}(p)|^{2}}
{[|p|+p^{2}]^{2}}dp\leq 
$$
$$
{(2\pi)}^{3} \varepsilon^{2}\int_{|p|\leq R}\frac{|\widehat{\cal K}(p)|^{2}|
\widehat{G}(p)|^{2}}{p^{2}}dp+
{(2\pi)}^{3} \varepsilon^{2}\int_{|p|>R}\frac{|\widehat{\cal K}(p)|^{2}
|\widehat{G}(p)|^{2}}{p^{2}}dp\leq
$$
\begin{equation}
\label{ub1}
\varepsilon^{2}\|{\cal K}\|_{L^{1}({\mathbb R}^{3})}^{2}\Bigg\{
\frac{1}{2\pi^{2}}\|G(x)\|_{L^{1}({\mathbb R}^{3})}^{2}R+
\frac{1}{R^{2}}\|G(x)\|_{L^{2}({\mathbb R}^{3})}^{2}\Bigg\}.
\end{equation}
Evidently, for $v(x)\in B_{\rho}$ we have
$$
\|u_{0}+v\|_{L^{2}({\mathbb R}^{3})}\leq \|u_{0}\|_{H^{2}({\mathbb R}^{3})}+1.
$$
Sobolev embedding (\ref{e}) yields that
$$
|u_{0}+v|\leq c_{e}(\|u_{0}\|_{H^{2}({\mathbb R}^{3})}+1).
$$
Obviously,
$$
G(x)=\int_{0}^{u_{0}+v}g'(z)dz,
$$
such that
$$
|G(x)|\leq \hbox{sup}_{z\in I}|g'(z)||u_{0}+v|\leq M|u_{0}+v|,
$$
where the interval $I$ is defined in (\ref{i}).
Therefore,
$$
\|G(x)\|_{L^{2}({\mathbb R}^{3})}\leq M\|u_{0}+v\|_{L^{2}({\mathbb R}^{3})}\leq M
(\|u_{0}\|_{H^{2}({\mathbb R}^{3})}+1).
$$
Note that
$$
G(x)=\int_{0}^{u_{0}+v}dy\Big[\int_{0}^{y}g''(z)dz \Big].
$$
Hence,
$$
|G(x)|\leq \frac{1}{2}\hbox{sup}_{z\in I}|g''(z)||u_{0}+v|^{2}\leq
\frac{M}{2}|u_{0}+v|^{2},
$$
so that
\begin{equation}
\label{G1}
\|G(x)\|_{L^{1}({\mathbb R}^{3})}\leq \frac{M}{2}\|u_{0}+v\|_{L^{2}({\mathbb R}^{3})}^{2}
\leq \frac{M}{2}(\|u_{0}\|_{H^{2}({\mathbb R}^{3})}+1)^{2}.
\end{equation}
Thus, we arrive at the estimate from above on the right side of (\ref{ub1}) given by
$$
{\varepsilon}^{2}\|{\cal K}\|_{L^{1}({\mathbb R}^{3})}^{2}M^{2}
(\|u_{0}\|_{H^{2}({\mathbb R}^{3})}+1)^{2}
\Bigg\{\frac{(\|u_{0}\|_{H^{2}({\mathbb R}^{3})}+1)^{2}R}{ 8\pi^2}+\frac{1}{R^{2}}\Bigg\},
$$
where $R\in (0, +\infty)$. By virtue of Lemma 1.4 we derive the minimal value
of the expression above, such that 
\begin{equation}
\label{ul2ub}
\|u\|_{L^{2}({\mathbb R}^{3})}^{2}\leq
 {\varepsilon}^{2}\|{\cal K}\|
_{L^{1}({\mathbb R}^{3})}^{2}M^{2}(\|u_{0}\|_{H^{2}({\mathbb R}^{3})}+1)^{3\frac{1}{3}}
\frac{3}{2^{\frac{2}{3}}4\pi^{\frac{4}{3}}}.
\end{equation}
We recall (\ref{aux}).  Hence,
$$
[\sqrt{-\Delta}-\Delta]u(x)=\varepsilon
\int_{{\mathbb R}^{3}}{\cal K}(x-y)G(y)dy.
$$
Let us use the standard Fourier transform (\ref{f}), the analog of inequality
(\ref{fub}) applied to function $G$ and bound (\ref{G1}) to derive that
\begin{equation}
\label{32}
\|\Delta u\|_{L^{2}({\mathbb R}^{3})}^{2}\leq \varepsilon^{2}\|G\|_
{L^{1}({\mathbb R}^{3})}^{2}\|{\cal K}\|_{L^{2}({\mathbb R}^{3})}^{2} \leq \varepsilon^{2}\frac{M^{2}}{4}
(\|u_{0}\|_{H^{2}({\mathbb R}^{3})}+1)^{4}\|{\cal K}\|_{L^{2}({\mathbb R}^{3})}^{2}.
\end{equation}
According to the definition of the norm (\ref{n}) 
along with estimates (\ref{ul2ub}) and (\ref{32}), we arrive at
$$
\|u\|_{H^{2}({\mathbb R}^{3})}\leq \varepsilon (\|u_{0}\|_{H^{2}({\mathbb R}^{3})}+1)^{2}\frac{M}{2}
\times
$$
\begin{equation}
\label{uh3e}  
 \Bigg[\frac{\|{\cal K}\|_{L^{1}({\mathbb R}^{3})}^{2}(\|u_{0}\|_{H^{2}
({\mathbb R}^{3})}+1)^{-\frac{2}{3}}3}{2^{\frac{2}{3}}{\pi}^{\frac{4}{3}}} 
+\|{\cal K}\|_{L^{2}({\mathbb R}^{3})}^{2}\Bigg]^{\frac{1}{2}}\leq \rho
\end{equation}
for all the values of the parameter $\varepsilon$ satisfying condition (\ref{eps}).
Therefore, $u(x)\in B_{\rho}$ as well.

Let us suppose that for a certain $v(x)\in B_{\rho}$ there exist
two solutions $u_{1,2}(x)\in B_{\rho}$ of equation (\ref{aux}). Clearly, the
difference function $w(x):=u_{1}(x)-u_{2}(x) \in H^{2}({\mathbb R}^{3})$ is a solution
of the homogeneous problem
$$
[\sqrt{-\Delta}-\Delta]w=0.
$$
Obviously, the operator $l: H^{2}({\mathbb R}^{3})\to L^{2}({\mathbb R}^{3})$
introduced in (\ref{l}) does not have any 
nontrivial zero modes. Therefore, $w(x)$ vanishes in
${\mathbb R}^{3}$. This means that (\ref{aux}) defines a map
$\tau_{g}: B_{\rho}\to B_{\rho}$ for all the values of $\varepsilon$, which
satisfy inequality (\ref{eps}).

We aim to establish that under the stated assumptions this map is a strict
contraction. Let us choose arbitrarily $v_{1,2}(x)\in B_{\rho}$. The argument above
gives us that
$u_{1,2}:=\tau_{g}v_{1,2}\in B_{\rho}$ as well for the values of $\varepsilon$ satisfying bound
(\ref{eps}). According to (\ref{aux}), we have
\begin{equation}
\label{aux1}
[\sqrt{-\Delta}-\Delta]u_{1}(x)=\varepsilon \int_{{\mathbb R}^{3}}
{\cal K}(x-y)g(u_{0}(y)+v_{1}(y))dy,
\end{equation}
\begin{equation}
\label{aux2}
[\sqrt{-\Delta}-\Delta]u_{2}(x)=\varepsilon \int_{{\mathbb R}^{3}}
{\cal K}(x-y)g(u_{0}(y)+v_{2}(y))dy.
\end{equation}
Let us introduce
$$
G_{1}(x):=g(u_{0}(x)+v_{1}(x)), \quad G_{2}(x):=g(u_{0}(x)+v_{2}(x)).
$$
Apply the standard Fourier transform (\ref{f}) to both sides of
equations (\ref{aux1}) and (\ref{aux2}). This implies that
$$
\widehat{u_{1}}(p)=\varepsilon (2\pi)^{\frac{3}{2}}
\frac{\widehat{\cal K}(p)\widehat{G_{1}}(p)}{|p|+p^{2}}, \quad
\widehat{u_{2}}(p)=\varepsilon (2\pi)^{\frac{3}{2}}
\frac{\widehat{\cal K}(p)\widehat{G_{2}}(p)}{|p|+p^{2}}.
$$
Hence,
\begin{equation}
\label{u12n2d}  
\|u_{1}-u_{2}\|_{L^{2}({\mathbb R}^{3})}^{2}=\varepsilon^{2}{(2\pi)}^{3}
\int_{{\mathbb R}^{3}}\frac{|\widehat{\cal K}(p)|^{2}
|{\widehat{G_{1}}(p)}-{\widehat{G_{2}}(p)}|^{2}}{[|p|+p^{2}]^{2}}dp.
\end{equation}
The right side of equality (\ref{u12n2d}) can be trivially bounded from above by virtue of
(\ref{fub}) as
$$
\varepsilon^{2}{(2\pi)}^{3}\int_{|p|\leq R}\frac{|\widehat{\cal K}(p)|^{2}
|{\widehat{G_{1}}(p)}-{\widehat{G_{2}}(p)}|^{2}}{p^{2}}dp+
$$
$$  
\varepsilon^{2}{(2\pi)}^{3}\int_{|p|>R}\frac{|\widehat{\cal K}(p)|^{2}
|{\widehat{G_{1}}(p)}-{\widehat{G_{2}}(p)}|^{2}}{p^{2}}dp \leq 
$$
$$
\varepsilon^{2}\|{\cal K}\|_{L^{1}({\mathbb R}^{3})}^{2}\Bigg\{\frac{1}
{2\pi^{2}}\|G_{1}(x)-G_{2}(x)\|_{L^{1}({\mathbb R}^{3})}^{2}R+
\frac{\|G_{1}(x)-G_{2}(x)\|_{L^{2}({\mathbb R}^{3})}^{2}}{R^{2}}\Bigg\},
$$
where $R\in (0,+\infty)$. Evidently,
$$
G_{1}(x)-G_{2}(x)=\int_{u_{0}+v_{2}}^{u_{0}+v_{1}}g'(z)dz.
$$
Thus,
$$
|G_{1}(x)-G_{2}(x)|\leq \hbox{sup}_{z\in I}|g'(z)||v_{1}(x)-v_{2}(x)|\leq
M|v_{1}(x)-v_{2}(x)|,
$$
such that
$$
\|G_{1}(x)-G_{2}(x)\|_{L^{2}({\mathbb R}^{3})}\leq M\|v_{1}-v_{2}\|_
{L^{2}({\mathbb R}^{3})}\leq M\|v_{1}-v_{2}\|_{H^{2}({\mathbb R}^{3})}.
$$
Clearly,
$$
G_{1}(x)-G_{2}(x)=\int_{u_{0}+v_{2}}^{u_{0}+v_{1}}dy \Big[\int_{0}^{y}g''(z)dz \Big].
$$
Hence, $G_{1}(x)-G_{2}(x)$ can be easily estimated from above in the absolute
value by
$$
\frac{1}{2}\hbox{sup}_{z\in I}|g''(z)||(v_{1}-v_{2})(2u_{0}+
v_{1}+v_{2})|\leq\frac{M}{2}|(v_{1}-v_{2})(2u_{0}+v_{1}+v_{2})|.
$$
Let us use the Schwarz inequality to obtain the upper bound on the norm
$$
\|G_{1}(x)-G_{2}(x)\|_{L^{1}({\mathbb R}^{3})}\leq
\frac{M}{2}\|v_{1}-v_{2}\|_{L^{2}({\mathbb R}^{3})}\|2u_{0}+v_{1}+v_{2}\|_
{L^{2}({\mathbb R}^{3})}\leq
$$
\begin{equation}
\label{g12}
M\|v_{1}-v_{2}\|_{H^{2}({\mathbb R}^{3})}
(\|u_{0}\|_{H^{2}({\mathbb R}^{3})}+1).
\end{equation}
Then we arrive at the estimate from above for
$\|u_{1}(x)-u_{2}(x)\|_{L^{2}({\mathbb R}^{3})}^{2}$ given by
$$
\varepsilon^{2}\|{\cal K}\|
_{L^{1}({\mathbb R}^{3})}^{2}M^{2}\|v_{1}-v_{2}\|_{H^{2}({\mathbb R}^{3})}^{2}
\Big\{\frac{1}{2{\pi}^{2}}(\|u_{0}\|_{H^{2}({\mathbb R}^{3})}+1)^{2}
R+\frac{1}{R^{2}}\Big\}.
$$
Recall Lemma 1.4 to minimize this expression over
$R\in (0,+\infty)$. We derive
$$
\|u_{1}(x)-u_{2}(x)\|_{L^{2}({\mathbb R}^{3})}^{2}\leq
$$
\begin{equation}
\label{u12n}
\varepsilon^{2}\|{\cal K}\|_{L^{1}({\mathbb R}^{3})}^{2}M^{2}
\|v_{1}-v_{2}\|_{H^{2}({\mathbb R}^{3})}^{2}
\frac{3}{(2\pi)^{\frac{4}{3}}}
(\|u_{0}\|_{H^{2}({\mathbb R}^{3})}+1)^{\frac{4}{3}}.
\end{equation}
According to equalities (\ref{aux1}) and (\ref{aux2}), we have
$$
[\sqrt{-\Delta}-\Delta](u_{1}(x)-u_{2}(x))=\varepsilon
\int_{{\mathbb R}^{3}}{\cal K}(x-y)[G_{1}(y)-G_{2}(y)]dy.
$$
We apply here the standard Fourier transform (\ref{f}) along with bounds
(\ref{fub}) and (\ref{g12}). This gives us
$$
\|\Delta (u_{1}-u_{2})\|_{L^{2}({\mathbb R}^{3})}^{2}\leq \varepsilon^{2}\|{\cal K}\|_{L^{2}({\mathbb R}^{3})}^{2}
\|G_{1}-G_{2}\|_{L^{1}({\mathbb R}^{3})}^{2}\leq
$$
\begin{equation}
\label{d12}
\varepsilon^{2}\|{\cal K}\|_{L^{2}({\mathbb R}^{3})}^{2}M^{2}
\|v_{1}-v_{2}\|_{H^{2}({\mathbb R}^{3})}^{2}(\|u_{0}\|_{H^{2}({\mathbb R}^{3})}+1)^{2}.
\end{equation}
By means of (\ref{u12n}) and (\ref{d12}), the norm
$\|u_{1}-u_{2}\|_{H^{2}({\mathbb R}^{3})}$ can be estimated from above by the quantity
$$    
\varepsilon M(\|u_{0}\|_{H^{2}({\mathbb R}^{3})}+1)
\Bigg\{\frac{\|{\cal K}\|_{L^{1}({\mathbb R}^{3})}^{2}
(\|u_{0}\|_{H^{2}({\mathbb R}^{3})}+1)^{-\frac{2}{3}}3}
{(2\pi)^{\frac{4}{3}}}+\|{\cal K}\|_{L^{2}({\mathbb R}^{3})}^{2}\Bigg\}^{\frac{1}{2}}\times
$$
\begin{equation}
\label{contr}  
 \|v_{1}-v_{2}\|_{H^{2}({\mathbb R}^{3})}.
\end{equation}
Note that it can be easily derived from (\ref{eps}) that the constant in 
(\ref{contr}) is less than one.
This means that the map $\tau_{g}: B_{\rho}\to B_{\rho}$ defined by equation
(\ref{aux}) is a strict contraction for all the values of the parameter $\varepsilon$
satisfying condition (\ref{eps}). Its unique fixed point $u_{p}(x)$ is the
only solution of problem (\ref{pert}) in the ball $B_{\rho}$. Recall inequality
(\ref{uh3e}). Thus, $\|u_{p}(x)\|_{H^{2}({\mathbb R}^{3})}\to 0$ as
$\varepsilon\to 0$.
The resulting
$u(x)\in H^{2}({\mathbb R}^{3})$ defined in (\ref{r}) solves
equation (\ref{p}). \hfill\lanbox

\bigskip

Let us turn our attention to establishing the validity of the second main
proposition of the article.

\bigskip


\setcounter{equation}{0}

\section{\bf The continuity of the resulting solution}

\bigskip

\noindent
{\it Proof of Theorem 1.5.} Evidently, for all the values of 
$\varepsilon$, which satisfy bound (\ref{eps}),  we have
$$
u_{p,1}=\tau_{g_{1}}u_{p,1}, \quad u_{p,2}=\tau_{g_{2}}u_{p,2}.
$$
Hence,
$$
u_{p,1}-u_{p,2}=\tau_{g_{1}}u_{p,1}-\tau_{g_{1}}u_{p,2}+\tau_{g_{1}}u_{p,2}-
\tau_{g_{2}}u_{p,2}.
$$
Obviously,
$$
\|u_{p,1}-u_{p,2}\|_{H^{2}({\mathbb R}^{3})}\leq\|\tau_{g_{1}}u_{p,1}-\tau_{g_{1}}
u_{p,2}\|_{H^{2}({\mathbb R}^{3})}+\|\tau_{g_{1}}u_{p,2}-\tau_{g_{2}}u_{p,2}\|_
{H^{2}({\mathbb R}^{3})}.
$$
By virtue of estimate (\ref{contr}), 
$$
\|\tau_{g_{1}}u_{p,1}-\tau_{g_{1}}u_{p,2}\|_{H^{2}({\mathbb R}^{3})}\leq \varepsilon
\sigma\|u_{p,1}-u_{p,2}\|_{H^{2}({\mathbb R}^{3})}.
$$
Clearly, $\varepsilon \sigma<1$ because the map
$\tau_{g_{1}}: B_{\rho}\to  B_{\rho}$ is a strict contraction under the given
conditions. Let us introduce the positive constant
\begin{equation}
\label{sig}  
\sigma:=M(\|u_{0}\|_{H^{2}({\mathbb R}^{3})}+1)
\Bigg\{\frac{\|{\cal K}\|_{L^{1}({\mathbb R}^{3})}^{2}(\|u_{0}\|
_{H^{2}({\mathbb R}^{3})}+1)^{-\frac{2}{3}}3}
{(2\pi)^{\frac{4}{3}}}+\|{\cal K}\|_{L^{2}({\mathbb R}^{3})}^{2}\Bigg\}^{\frac{1}{2}}.
\end{equation}
Thus,
\begin{equation}
\label{sigma}
(1-\varepsilon \sigma)\|u_{p,1}-u_{p,2}\|_{H^{2}({\mathbb R}^{3})}\leq
\|\tau_{g_{1}}u_{p,2}-\tau_{g_{2}}u_{p,2}\|_{H^{2}({\mathbb R}^{3})}.
\end{equation}
Recall that $\tau_{g_{2}}u_{p,2}=u_{p,2}$. Let us define
$\eta(x):=\tau_{g_{1}}u_{p,2}$. We have
\begin{equation}
\label{12}
[\sqrt{-\Delta}-\Delta]\eta(x)=\varepsilon \int_{{\mathbb R}^{3}}
{\cal K}(x-y)g_{1}(u_{0}(y)+u_{p,2}(y))dy,
\end{equation}
\begin{equation}
\label{22}
[\sqrt{-\Delta}-\Delta]u_{p,2}(x)=\varepsilon \int_{{\mathbb R}^{3}}
{\cal K}(x-y)g_{2}(u_{0}(y)+u_{p,2}(y))dy.
\end{equation}
Let us introduce 
$$
G_{1, 2}(x):=g_{1}(u_{0}(x)+u_{p,2}(x)), \quad G_{2, 2}(x):=g_{2}(u_{0}(x)+u_{p,2}(x)).
$$
We apply the standard Fourier transform (\ref{f}) to both sides of
equations (\ref{12}) and (\ref{22}). This gives us
$$
\widehat{\eta}(p)=\varepsilon (2 \pi)^{\frac{3}{2}} \frac{\widehat{\cal K}(p)
\widehat{G_{1, 2}}(p)}{|p|+p^{2}}, \quad
\widehat{u_{p,2}}(p)=\varepsilon (2 \pi)^{\frac{3}{2}} \frac{\widehat{\cal K}(p)
\widehat{G_{2, 2}}(p)}{|p|+p^{2}}.
$$
Therefore,
\begin{equation}
\label{xiup2n}  
\|\eta(x)-u_{p,2}(x)\|_{L^{2}({\mathbb R}^{3})}^{2}=\varepsilon^{2}{(2\pi)}^{3}
\int_{{\mathbb R}^{3}}\frac{|{\widehat{\cal K}}(p)|^{2}|\widehat{G_{1, 2}}(p)-
\widehat{G_{2, 2}}(p)|^{2}}{[|p|+p^{2}]^{2}}dp.
\end{equation}
Let us use (\ref{fub}) to obtain the estimate from above on the right side of (\ref{xiup2n}) as
$$
\varepsilon^{2}{(2\pi)}^{3}
\int_{|p|\leq R}\frac{|{\widehat{\cal K}}(p)|^{2}|\widehat{G_{1, 2}}(p)-
\widehat{G_{2, 2}}(p)|^{2}}{p^{2}}dp+
$$
$$
\varepsilon^{2}{(2\pi)}^{3}
\int_{|p|>R}\frac{|{\widehat{\cal K}}(p)|^{2}|\widehat{G_{1, 2}}(p)-
\widehat{G_{2, 2}}(p)|^{2}}{p^{2}}dp\leq 
$$
$$
\varepsilon^{2}\|{\cal K}\|_{L^{1}({\mathbb R}^{3})}^{2}\Bigg\{\frac{1}
{2{\pi}^{2}}\|G_{1, 2}-G_{2, 2}\|_{L^{1}({\mathbb R}^{3})}^{2}R+
\frac{\|G_{1, 2}-G_{2, 2}\|_{L^{2}({\mathbb R}^{3})}^{2}}{R^{2}}\Bigg\}
$$
with $R\in (0, +\infty)$. Note that 
$$
G_{1, 2}(x)-G_{2, 2}(x)=\int_{0}^{u_{0}(x)+u_{p,2}(x)}[g_{1}'(z)-g_{2}'(z)]dz.
$$
Then
$$
|G_{1, 2}(x)-G_{2, 2}(x)|\leq \hbox{sup}_{z\in I}|g_{1}'(z)-g_{2}'(z)|
|u_{0}(x)+u_{p,2}(x)|\leq
$$
$$
\|g_{1}-g_{2}\|_{C^{2}(I)}|u_{0}(x)+u_{p,2}(x)|,
$$
such that
$$
\|G_{1, 2}-G_{2, 2}\|_{L^{2}({\mathbb R}^{3})}\leq \|g_{1}-g_{2}\|_{C^{2}(I)}
\|u_{0}+u_{p,2}\|_{L^{2}({\mathbb R}^{3})}\leq
$$
$$
\|g_{1}-g_{2}\|_{C^{2}(I)}(\|u_{0}\|_{H^{2}({\mathbb R}^{3})}+1).
$$
Obviously, the equality
$$
G_{1, 2}(x)-G_{2, 2}(x)=\int_{0}^{u_{0}(x)+u_{p,2}(x)}dy\Big[\int_{0}^{y}
(g_{1}''(z)-g_{2}''(z))dz\Big]
$$
holds, so that
$$
|G_{1, 2}(x)-G_{2, 2}(x)|\leq \frac{1}{2}\hbox{sup}_{z\in I}|g_{1}''(z)-g_{2}''(z)|
|u_{0}(x)+u_{p,2}(x)|^{2}\leq
$$
$$
\frac{1}{2}\|g_{1}-g_{2}\|_{C^{2}(I)}|u_{0}(x)+u_{p,2}(x)|^{2}.
$$
Evidently,
$$
\|G_{1, 2}-G_{2, 2}\|_{L^{1}({\mathbb R}^{3})}\leq \frac{1}{2}
\|g_{1}-g_{2}\|_{C^{2}(I)}\|u_{0}+u_{p,2}\|_{L^{2}({\mathbb R}^{3})}^{2}\leq
$$
\begin{equation}
\label{G1222}
\frac{1}{2}\|g_{1}-g_{2}\|_{C^{2}(I)}(\|u_{0}\|_{H^{2}({\mathbb R}^{3})}+1)^{2}.
\end{equation}
This enables us to derive the upper bound on the norm
$\|\eta(x)-u_{p,2}(x)\|_{L^{2}({\mathbb R}^{3})}^{2}$ equal to
\begin{equation}
\label{xiup2n2}  
\varepsilon^{2}\|{\cal K}\|_{L^{1}({\mathbb R}^{3})}^{2}
(\|u_{0}\|_{H^{2}({\mathbb R}^{3})}+1)^{2}\|g_{1}-g_{2}\|_{C^{2}(I)}^{2}
\Big[\frac{1}{8\pi^{2}}(\|u_{0}\|_{H^{2}({\mathbb R}^{3})}+1)^{2}
R+\frac{1}{R^{2}}\Big].
\end{equation}
We minimize quantity (\ref{xiup2n2}) over $R\in (0, +\infty)$
by means of Lemma 1.4 above. Thus,
$$
\|\eta(x)-u_{p,2}(x)\|_{L^{2}({\mathbb R}^{3})}^{2}\leq
\varepsilon^{2}
\|{\cal K}\|_{L^{1}({\mathbb R}^{3})}^{2}(\|u_{0}\|_{H^{2}({\mathbb R}^{3})}+1)^{3\frac{1}{3}}
\|g_{1}-g_{2}\|_{C^{2}(I)}^{2}\frac{3}{2^{\frac{2}{3}}
4{\pi}^{\frac{4}{3}}}.
$$
Let us recall equations (\ref{12}) and (\ref{22}), namely
$$
[\sqrt{-\Delta}-\Delta]\eta(x)=\varepsilon \int_{{\mathbb R}^{3}}
{\cal K}(x-y)G_{1, 2}(y)dy,
$$
$$
[\sqrt{-\Delta}-\Delta]u_{p,2}(x)=\varepsilon \int_{{\mathbb R}^{3}}
{\cal K}(x-y)G_{2, 2}(y)dy.
$$
Hence,
$$
[\sqrt{-\Delta}-\Delta][\eta(x)-u_{p,2}(x)]=\varepsilon \int_{{\mathbb R}^{3}}{\cal K}(x-y)
[G_{1, 2}(y)-G_{2, 2}(y)]dy.
$$
We apply the standard Fourier transform (\ref{f}), use inequalities
(\ref{fub}), (\ref{G1222}) and arrive at
$$
\|\Delta [\eta(x)-u_{p,2}(x)]\|_{L^{2}({\mathbb R}^{3})}^{2}\leq
$$
$$
\varepsilon^{2}\|G_{1,2}-G_{2,2}\|_{L^{1}({\mathbb R}^{3})}^{2}\|{\cal K}\|_{L^{2}({\mathbb R}^{3})}^{2}  \leq
\frac{\varepsilon^{2}\|{\cal K}\|_{L^{2}({\mathbb R}^{3})}^{2}}{4}(\|u_{0}\|_{H^{2}({\mathbb R}^{3})}+1)^{4}
\|g_{1}-g_{2}\|_{C^{2}(I)}^{2}.
$$
Then,
$$
\|\eta(x)-u_{p,2}(x)\|_{H^{2}({\mathbb R}^{3})}\leq \varepsilon
\|g_{1}-g_{2}\|_{C^{2}(I)}(\|u_{0}\|_{H^{2}({\mathbb R}^{3})}+1)^{2}\times
$$
$$
\Bigg[
\frac{\|{\cal K}\|_{L^{1}({\mathbb R}^{3})}^{2}(\|u_{0}\|_{H^{2}
({\mathbb R}^{3})}+1)^{-\frac{2}{3}}3}
{{2}^{\frac{2}{3}}4{\pi}^{\frac{4}{3}}}+\frac{\|{\cal K}\|_{L^{2}({\mathbb R}^{3})}^{2}}{4}\Bigg]^
\frac{1}{2}.
$$
By virtue of inequality (\ref{sigma}) we obtain that
$$
\|u_{p,1}-u_{p,2}\|_{H^{2}({\mathbb R}^{3})}\leq
\frac{\varepsilon}{1-\varepsilon \sigma}(\|u_{0}\|_{H^{2}({\mathbb R}^{3})}+1)^{2}\times
$$
$$
\Bigg[\frac{\|{\cal K}\|_{L^{1}({\mathbb R}^{3})}^{2}
(\|u_{0}\|_{H^{2}({\mathbb R}^{3})}+1)^{-\frac{2}{3}}3}
{{2}^{\frac{2}{3}}4{\pi}^{\frac{4}{3}}}+
\frac{\|{\cal K}\|_{L^{2}({\mathbb R}^{3})}^{2}}{4}\Bigg]^{\frac{1}{2}}\|g_{1}-g_{2}\|_{C^{2}(I)}.
$$
We complete the proof of the theorem by means of equality (\ref{ressol}).
\hfill\lanbox

\bigskip


\setcounter{equation}{0}

\section{Auxiliary results}

\bigskip
\bigskip

Let us address the solvability for the linear
Poisson type problem with the difference of the square root of the negative Laplacian and the standard Laplacian in the left side and a square integrable right side, namely
\begin{equation}
\label{lp}
[\sqrt{-\Delta}-\Delta]u=f(x), \quad x\in {\mathbb R}^{d}, \quad d\geq 3.
\end{equation}
The validity of the auxiliary statement below can be easily established by
applying the standard Fourier transform (\ref{f}) to both sides of 
(\ref{lp}).

\bigskip

\noindent
{\bf Lemma 4.1.} {\it  Suppose that  $f(x): {\mathbb R}^{d}\to
{\mathbb R}, \ d\geq 3$ is nontrivial and
$f(x)\in L^{1} ({\mathbb R}^{d})\cap L^{2} ({\mathbb R}^{d})$.
Then equation (\ref{lp}) possesses a unique solution
$u(x)\in H^{2}({\mathbb R}^{d})$.}

\bigskip

\noindent
{\it Proof.} It can be easily demonstrated that if
$u(x)\in L^{2} ({\mathbb R}^{d})$ is a solution of problem (\ref{lp})
with a square integrable right side, it will belong to
$H^{2}({\mathbb R}^{d})$ as well. To see that, we apply the standard
Fourier transform (\ref{f}) to both sides of  equation (\ref{lp}). This yields
$$
(|p|+p^{2})\widehat{u}(p)=\widehat{f}(p)\in L^{2} ({\mathbb R}^{d}).
$$
Thus,
$$
\int_{{\mathbb R}^{d}}[|p|+p^{2}]^{2}|\widehat{u}(p)|^{2}dp<\infty.
$$
Evidently, the identity
$$
\|\Delta u\|_{L^{2} ({\mathbb R}^{d})}^{2}=\int_{{\mathbb R}^{d}}|p|^{4}
|\widehat{u}(p)|^{2}dp<\infty
$$
is valid, such that
$\Delta u\in L^{2} ({\mathbb R}^{d})$. We recall the definition
of the norm (\ref{n}) and arrive at $u(x)\in H^{2}({\mathbb R}^{d})$.

Let us establish the uniqueness of solutions for our problem. Suppose that
equation (\ref{lp}) admits two solutions
$u_{1, 2}(x)\in H^{2}({\mathbb R}^{d})$. Clearly, their difference
$w(x):=u_{1}(x)-u_{2}(x)\in H^{2}({\mathbb R}^{d})$. It is a solution of the homogeneous
problem
$$
[\sqrt{-\Delta}-\Delta]w=0.
$$
Note that the operator
$l: H^{2}({\mathbb R}^{d})\to L^{2}({\mathbb R}^{d})$ defined in (\ref{l})
does not have any nontrivial zero modes. Therefore, the function $w(x)$ vanishes in ${\mathbb R}^{d}$.

We apply the standard Fourier transform (\ref{f}) to both sides of problem
(\ref{lp}) and arrive at
\begin{equation}
\label{lpf}  
\widehat{u}(p)=\frac{\widehat{f}(p)}{|p|+p^{2}}
\chi_{\{|p|\leq 1\}}+
\frac{\widehat{f}(p)}{|p|+p^{2}}
\chi_{\{|p|>1\}}.
\end{equation}
Here and below $\chi_{A}$ will stand for the characteristic function of a set
$A\subseteq {\mathbb R}^{d}$. Obviously, the second term in the right side of
(\ref{lpf}) can be bounded from above in the absolute value by
$\displaystyle{\frac{|{\widehat f}(p)|}{2}\in L^{2}({\mathbb R}^{d})}$ by means of the
given condition.

Recall inequality (\ref{fub}).
Hence, the first term in the right side of (\ref{lpf}) can be estimated
from above in the absolute value by
\begin{equation}
\label{fps2}
\frac{\|f(x)\|_{L^{1}({\mathbb R}^{d})}}{(2\pi)^{\frac{d}{2}}|p|}\chi_{\{|p|\leq 1\}}.  
\end{equation}
It can be trivially checked that term
(\ref{fps2}) is contained in $L^{2}({\mathbb R}^{d})$ if $d\geq 3$.
\hfill\lanbox

\bigskip

Note that the solvability of the Poisson type equation in $H^{1}({\mathbb R}^{d}), \ d\geq 3$ involving only the square root
of the negative Laplacian in its left side and without any orthogonality conditions for its right side was established in Part 3) of
Lemma 3.1 of ~\cite{VV17} (see also ~\cite{VV181}). The solvability of the standard Poisson equation in $H^{2}({\mathbb R}^{d}), \ d\geq 5$ 
with just the negative Laplacian in the left side  and without any orthogonality relations for its right side was covered in
Lemma 7 of ~\cite{VV14} (see also ~\cite{VV15}).

We introduce the correspoding sequence of the approximate equations
related to problem (\ref{lp}) with $n\in {\mathbb N}$, namely
\begin{equation}
\label{lpn}
[\sqrt{-\Delta}-\Delta]u_{n}=f_{n}(x), \quad
x\in {\mathbb R}^{d}, \quad d\geq 3.
\end{equation}
The right sides of (\ref{lpn}) converge to the right side of (\ref{lp}) in the appropriate function spaces as
$n\to \infty$. Let us demonstrate that under the reasonable technical conditions
each equation (\ref{lpn}) admits a unique solution
$u_{n}(x)\in H^{2}({\mathbb R}^{d})$, limiting problem (\ref{lp}) possesses
a unique solution $u(x)\in H^{2}({\mathbb R}^{d})$ and
$u_{n}(x)\to u(x)$ in $H^{2}({\mathbb R}^{d})$ as $n\to \infty$. This is
the so called {\it solvability in the sense of sequences} for equation
(\ref{lp}) (see ~\cite{V2011},  also  ~\cite{EV22}, ~\cite{VV181}).  The final proposition of the article is as follows.

\bigskip

\noindent
{\bf Lemma 4.2.} {\it  Let  $n\in {\mathbb N}, \  f_{n}(x): {\mathbb R}^{d}\to {\mathbb R}, \ d\geq 3$ and
$f_{n}(x)\in L^{1} ({\mathbb R}^{d})\cap L^{2} ({\mathbb R}^{d})$, such that
$f_{n}(x)\to f(x)$ in $L^{1} ({\mathbb R}^{d})$ and
$f_{n}(x)\to f(x)$ in $L^{2} ({\mathbb R}^{d})$ as $n\to \infty$ and $f(x)$ does not vanish identically in ${\mathbb R}^{d}$.
Then equations (\ref{lp}) and (\ref{lpn}) admit unique solutions
$u(x)\in H^{2}({\mathbb R}^{d})$ and $u_{n}(x)\in H^{2}({\mathbb R}^{d})$
respectively, so that $u_{n}(x)\to u(x)$ in $H^{2}({\mathbb R}^{d})$ as
$n\to \infty$.}

\bigskip

\noindent
{\it Proof.} Let us use the result of Lemma 4.1 above. Thus, equations
(\ref{lp}) and (\ref{lpn}) possess unique solutions
$u(x)\in H^{2}({\mathbb R}^{d})$ and
$u_{n}(x)\in H^{2}({\mathbb R}^{d}), \ n\in {\mathbb N}$ respectively.

We suppose that $u_{n}(x)\to u(x)$ in $L^{2}({\mathbb R}^{d})$ as
$n\to \infty$. It can be trivially checked that $u_{n}(x)\to u(x)$ in
$H^{2}({\mathbb R}^{d})$ as $n\to \infty$ as well. By virtue of
(\ref{lpn}) and (\ref{lp}), we derive
$$
[\sqrt{-\Delta}-\Delta](u_{n}(x)-u(x))=f_{n}(x)-f(x).
$$
Using the standard Fourier transform (\ref{f}), we obtain that
$$
\|\Delta (u_{n}(x)-u(x))\|_{L^{2}({\mathbb R}^{d})}\leq
\|f_{n}(x)-f(x)\|_{L^{2}({\mathbb R}^{d})}\to 0, \quad n\to \infty
$$
as we assume. Let us recall the definition of the norm (\ref{n}). Therefore,
$u_{n}(x)\to u(x)$ in $H^{2}({\mathbb R}^{d})$ as $n\to \infty$.

We apply transform (\ref{f}) to both sides of problems (\ref{lp}) and (\ref{lpn}). This
gives us
\begin{equation}
\label{unuhp}  
\widehat{u_{n}}(p)-\widehat{u}(p)=\frac{\widehat{f_{n}}(p)-\widehat{f}(p)}
{|p|+p^{2}}\chi_{\{|p|\leq 1\}}+\frac{\widehat{f_{n}}(p)-\widehat{f}(p)}
{|p|+p^{2}}\chi_{\{|p|>1\}}.        
\end{equation}
Evidently, the second term in the right side of (\ref{unuhp}) can be estimated
from above in the absolute value by
$\displaystyle{\frac{|\widehat{f_{n}}(p)-\widehat{f}(p)|}{2}}$. This implies that
$$
\Bigg\|\frac{\widehat{f_{n}}(p)-\widehat{f}(p)}{|p|+p^{2}}
\chi_{\{|p|>1\}}\Bigg\|_{L^{2}({\mathbb R}^{d})}\leq \frac{1}{2}
\|f_{n}(x)-f(x)\|_{L^{2}({\mathbb R}^{d})}\to 0, \quad n\to \infty
$$
as assumed. Clearly, the first term in the right side of (\ref{unuhp}) can be bounded
from above in the absolute value using inequality (\ref{fub}) by
$$
\frac{\|f_{n}(x)-f(x)\|_{L^{1}({\mathbb R}^{d})}}{(2\pi)^{\frac{d}{2}}|p|}
\chi_{\{|p|\leq 1\}}.
$$
Hence,
\begin{equation}
\label{fnhfhpsdf}
\Bigg\|\frac{\widehat{f_{n}}(p)-\widehat{f}(p)}{|p|+p^{2}}
\chi_{\{|p|\leq 1\}}\Bigg\|_{L^{2}({\mathbb R}^{d})}\leq
\frac{\|f_{n}(x)-f(x)\|_{L^{1}({\mathbb R}^{d})}}{(2\pi)^{\frac{d}{2}}}
\sqrt{\frac{|S^{d}|}{d-2}}.
\end{equation}
Here $|S^{d}|$ denotes the Lebesgue measure of the unit sphere in ${\mathbb R}^{d}$.
Note that the right side of (\ref{fnhfhpsdf}) converges to zero as $n\to \infty$ according
to the given condition. This means that
$$
u_{n}(x)\to u(x) \quad in \quad L^{2}({\mathbb R}^{d}), \quad d\geq 3 \quad as \quad
n\to \infty,
$$
which completes the proof of the lemma.
\hfill\lanbox

\bigskip


\section*{Acknowledgements}

Vitali Vougalter is grateful to Israel Michael Sigal for the partial support
by the NSERC grant NA 7901. 
The research was carried out within the state assignment (project no. FSSF-2026-0013).

\end{document}